\documentclass[11pt,reqno]{amsart}
\usepackage{amsmath,amssymb,mathrsfs,needspace,booktabs,mathtools,array,graphicx,tikz,placeins}
\usepackage[colorlinks=true,allcolors=blue]{hyperref}
\allowdisplaybreaks
\newtheorem{theorem}{Theorem}[section]
\newtheorem{lemma}[theorem]{Lemma}
\newtheorem{proposition}[theorem]{Proposition}
\newtheorem{corollary}[theorem]{Corollary}

\newtheorem{question}[theorem]{Question}
\usetikzlibrary{calc,arrows.meta,positioning,decorations.markings}
\tikzset{crossarrow/.style={draw=black!85,line width=.7pt,postaction={decorate},decoration={markings,mark=at position .41 with {\arrow{Stealth[length=1.7mm]}}}}}
\theoremstyle{definition}

\newcommand{\scaf}[3]{\mathopen{[\mkern-2.65mu[}#1;#2\mathclose{]\mkern-2.65mu]}_{#3}}
\newcommand{\gscaf}[4][-3mu]{%
  \left[\mkern#1\left[
  \vcenter{\hbox{#2}};#3
  \right]\mkern#1\right]_{#4}}
\DeclareMathOperator{\Th}{Th}

\newcommand{\one}{\mathbf 1}\newcommand{\D}{\mathcal D}
\tikzset{edge/.style={draw=black!85,line width=.65pt},root/.style={circle,fill=red!75!black,inner sep=2pt},int/.style={circle,fill=black,inner sep=1.6pt},lab/.style={font=\scriptsize,fill=white,inner sep=1pt},seam/.style={draw=black!40,dashed,thin}}
\definecolor{rootred}{RGB}{191,34,47}
\hypersetup{pdftitle={Planar scaffold duality in association schemes},pdfauthor={Chin-Yen Lee}}
\newtheorem*{introresult}{Theorem A}
\newtheorem*{pqintro}{Theorem B}
\begin{document}
\title[Planar scaffold duality]{Planar scaffold duality in association schemes}
\author[Lee]{Chin-Yen Lee}
\email{109281001@cc.ncu.edu.tw}
\begin{abstract}
We study Martin's conjecture on scaffold duality in the normalized form proposed by Liang, Tan, Tanaka and Wang.
We prove that a commutative association scheme admits a planar dual if and only if it satisfies the normalized dual of every equational scaffold implication valid in all commutative schemes with the same number of classes.
For $Q$-polynomial schemes, it suffices to consider $P$-polynomial sources.
We also answer a question of Jaeger by constructing a formally self-dual scheme satisfying $K_4$ duality but admitting no planar dual.
\end{abstract}
\maketitle\enlargethispage{6pt}

\section{Introduction}\label{sec:intro}
The $P$-polynomial and $Q$-polynomial settings in the theory of association
schemes share many definitions and results. Sometimes even a proof carries
over. For example, Collins~\cite[Lemma~2.2]{collins} proved that every
bipartite distance-regular graph of diameter three or four is thin.
Lansdown, Martin, Munemasa, Suda and Tanaka~\cite[Proposition~5.8]{lmmst}
observed that the same proof, suitably dualized, establishes dual
thinness in the $Q$-bipartite case under their hypotheses. What makes such a transfer possible?

The algebraic basis for this correspondence is already present in every commutative association scheme.
Let $X$ be a finite set of size $n$. 
A commutative association scheme on $X$ with $d$ classes is a family of nonzero $(0,1)$-matrices $A_0,\dots,A_d$ indexed by $X\times X$, with $A_0=I$ and
$\sum_{i=0}^d A_i=J$, closed under transposition, whose complex span $\mathcal A$ is a commutative matrix algebra.
The \emph{Bose--Mesner algebra} $\mathcal A$ of the scheme has two
distinguished bases, the adjacency matrices $A_0,\dots,A_d$ and the
primitive idempotents $E_0,\dots,E_d$, where $E_0=J/n$ and
$\sum_{i=0}^d E_i=I$. Ordinary multiplication and entrywise
multiplication $\circ$ play complementary roles in these bases.
\begin{align*}
 A_i A_j &= \sum_{h=0}^d p_{ij}^h A_h,
 & n(E_i\circ E_j) &= \sum_{h=0}^d q_{ij}^h E_h,\\
 A_i\circ A_j &= \delta_{ij} A_i,
 & E_i E_j &= \delta_{ij} E_i.
\end{align*}
The coefficients $p_{ij}^h$ and $q_{ij}^h$ are called the intersection numbers
and the Krein parameters, respectively.
For a symmetric association scheme with $d\ge1$, an ordering $A_0,\dots,A_d$ is called $P$-polynomial if $A_i$ is a polynomial of degree $i$ in $A_1$ for every $i$. 
Dually, an ordering $E_0,\dots,E_d$ is called $Q$-polynomial if $E_i$ is a polynomial of degree $i$ in $E_1$ with respect to entrywise multiplication.
The scheme is called $P$-polynomial (resp. $Q$-polynomial) if it admits such an ordering.
For further details, see Bannai and Ito \cite{BI}.

Jaeger~\cite[Section~6.2]{jaeger} studied this exchange of products through
planar duality for Bose--Mesner algebras. Martin~\cite[Section~4]{martin}
used scaffolds to express the correspondence graphically.
We use a formal, edge-labelled version of his scaffolds.

An $\mathcal I$-labelled \emph{scaffold} is a triple $S=(G,\mathbf r,\lambda)$
consisting of a finite directed multigraph $G$, an ordered tuple
$\mathbf r=(r_0,\dots,r_{k-1})$ of roots and an edge labelling
$\lambda:E(G)\to\mathcal I$. The number $k$ of roots is the \emph{order}
of $S$.

Given a matrix $w(i)$ indexed by $X\times X$ for each $i\in\mathcal I$,
we define the evaluation of $S$ by
\begin{equation*}
 \scaf{S}{w}{X}
 =\sum_{\varphi:V(G)\to X}
 \left(\prod_{e=(u,v)\in E(G)}
 w(\lambda(e))_{\varphi(u),\varphi(v)}\right)
 \mathbf e_{\varphi(r_0)}\otimes\cdots\otimes\mathbf e_{\varphi(r_{k-1})}
 \in (\mathbb C^X)^{\otimes k},
\end{equation*}
where the $\mathbf e_x$ are the standard basis vectors. The evaluation is a
scalar for $k=0$, a vector for $k=1$ and a matrix for $k=2$.
For $\mathcal I=\{0,\dots,d\}$ we write $\scaf{S}{A}{X}$ and $\scaf{S}{E}{Y}$
for the assignments $i\mapsto A_i^X$ and $i\mapsto E_i^Y$, respectively.

A \emph{standard planar scaffold} is a nonempty connected scaffold embedded
in a disk. Its roots are distinct and occur in the prescribed clockwise order
on the boundary. All other vertices and all edge interiors lie in the open disk.
Connectivity refers to the underlying undirected graph.
The embedding is part of the data.

For $k>0$ the \emph{circular dual} $\delta S$ has one vertex in each face
of the disk. Each edge is crossed from its left face to its right face,
retaining its label. The boundary arcs determine the dual roots
(Section~\ref{sec:setup}). For $k=0$ we write $\delta G=G^\vee$ for the
directed dual on the sphere.

Let $\mathcal F_k$ be the free complex vector space on standard planar
scaffolds of order $k$ with label set $\mathcal I$. Evaluation and duality
extend linearly to $\mathcal F_k$.

For example, the circular dual of the two-edge path $S_{ij}$ consists of
two parallel edges. Red vertices indicate roots. With the roots ordered
from left to right, the two evaluations are
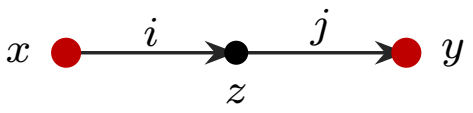
\begin{center}\small
\begin{tabular}{@{}c@{\hspace{19mm}}c@{}}
\raisebox{-.5\height}{\begin{tikzpicture}[scale=0.93,>=Stealth]
\coordinate (x) at (-1.21,0);
\coordinate (y) at (1.21,0);
\coordinate (z) at (0,0);
\draw[edge,->] (x) -- node[lab,above]{$i$} (z);
\draw[edge,->] (z) -- node[lab,above]{$j$} (y);
\node[root,label={[font=\scriptsize]left:$x$}] at (x) {};
\node[root,label={[font=\scriptsize]right:$y$}] at (y) {};
\node[int,label={[font=\scriptsize]below:$z$}] at (z) {};
\end{tikzpicture}} &
\raisebox{-.5\height}
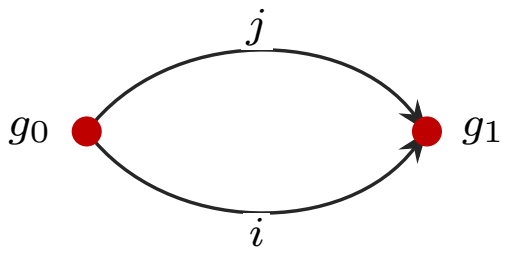
{\begin{tikzpicture}[scale=0.93,>=Stealth]
\coordinate (g) at (-1.21,0);
\coordinate (h) at (1.21,0);
\draw[edge,->] (g) to[bend left=53] node[lab,above]{$j$} (h);
\draw[edge,->] (g) to[bend right=53] node[lab,below]{$i$} (h);
\node[root,label={[font=\scriptsize]left:$g_0$}] at (g) {};
\node[root,label={[font=\scriptsize]right:$g_1$}] at (h) {};
\end{tikzpicture}}\\[3pt]
$S_{ij}$ & $\delta S_{ij}$\\[4pt]
$\scaf{S_{ij}}{A}{X}=A_i^X A_j^X$
& $\scaf{\delta S_{ij}}{E}{Y}=E_i^Y\circ E_j^Y$.
\end{tabular}
\end{center}

Martin~\cite[Conjecture~4.1]{martin} asked whether implications between
scaffold equations remain valid on passing to their duals.
Liang, Tan, Tanaka and Wang (LTTW)~\cite[Conjecture~2.1]{lttw}
introduced a normalization and proved their conjecture when both
quantifiers are restricted to translation schemes~\cite[Theorem~2.2]{lttw}.
For a positive integer $n$, set
\begin{align*}
 \delta_n S=n^{v(S)}\delta S,
\end{align*}
where $v(S)$ denotes the number of vertices of the underlying graph of $S$. We extend
$\delta_n$ linearly.
We work with formal equational implications
\begin{align*}
 \Phi=\left(\bigwedge_{j=1}^t(F_j=0)\quad\Longrightarrow\quad F=0\right),
\end{align*}
where $F_j\in\mathcal F_{k_j}$ and $F\in\mathcal F_k$ have coefficients
independent of the scheme. The orders may vary from one equation to
another. We allow $t=0$, in which case the implication is a single equation.
We write $\scaf{\Phi}{A}{X}$ for the truth value of
\begin{align*}
 \bigwedge_{j=1}^t\big(\scaf{F_j}{A}{X}=0\big)
 \quad\Longrightarrow\quad \scaf{F}{A}{X}=0.
\end{align*}
For a scheme $Y$ on $n$ points, $\scaf{\delta_n\Phi}{E}{Y}$ denotes the
truth value obtained by applying $\delta_n$ to each combination and
evaluating on the primitive idempotents of $Y$.

LTTW ask whether every universally valid implication transfers in this
sense. They also allow inequations and additional unlabelled relations.
We focus on equations and complete bases. The counterexample in
Section~\ref{sec:petersen} applies to the full LTTW conjecture.

Let $X$ and $Y$ be commutative $d$-class schemes on $n$ points.
Pair $A_i^X$ with $E_i^Y$ for $0\le i\le d$, with $A_0^X=I$ and
$E_0^Y=J/n$. We write $X\sim_{\mathrm{pl}}Y$ if
\begin{align*}
 \scaf{G}{A}{X}=n^{v(G)-1}\scaf{G^\vee}{E}{Y}
\end{align*}
for every standard planar scaffold $G$ of order zero. 
We then call $X$ a \emph{planar dual} of $Y$. 
This extends Jaeger's planar duality property~\cite[Equation~(57)]{jaeger}
to a pair of schemes.
Let $\D$ denote the class of schemes admitting a planar dual for the
specified ordering of the primitive idempotents.
An implication is valid in all $d$-class schemes if it holds for every such scheme and every ordering of its adjacency matrices with $A_0=I$.

\begin{introresult}
Let $Y$ be a commutative $d$-class scheme with its primitive idempotents
indexed by $0,\dots,d$ and $E_0=J/|Y|$.
Every equational scaffold implication valid in all commutative $d$-class schemes holds in normalized dual form at $Y$ if and only if $Y$ admits a planar dual.
\end{introresult}

Theorem~A is proved as Theorem~\ref{thm:exact}.
For fixed $n$ and $d$, a single one-root implication with integer coefficients
tests this property for every $d$-class scheme on $n$ points.

In the polynomial settings, Theorem~A has the following consequence
(Corollary~\ref{cor:pqrows}).

\begin{pqintro}
Let $Y$ be a symmetric $Q$-polynomial scheme with ordering
$E_0,\dots,E_d$, where $d\ge1$.
The following are equivalent.
\begin{enumerate}
\item $Y$ admits a planar dual that is $P$-polynomial
      in the paired ordering.
\item Every implication valid in all $P$-polynomial schemes
      of diameter $d$ with their distance labels holds in
      normalized dual form at $Y$.
\item Every implication valid in all commutative $d$-class
      schemes holds in normalized dual form at $Y$.
\end{enumerate}
\end{pqintro}

In Section~\ref{sec:setup} we show how to reduce scaffold equations to
scalar equations. In Section~\ref{sec:main} we give the counterexample and
prove Theorems~A and~B. In Section~\ref{sec:models} we give examples
and answer Jaeger's question. In Section~\ref{sec:openproblems} we conclude
with two open questions.

\section{Planar scaffolds and scalar evaluations}\label{sec:setup}
\subsection{The two bases and the disk boundary}
Let $X$ be a commutative $d$-class association scheme on $n$ points, with bases indexed as in the Introduction. 
The adjacency matrices are real, the primitive idempotents are Hermitian, and transposition permutes each basis. 
We use $k_i$ for the valency of $A_i$ and $m_i$ for the multiplicity of $E_i$. 
We use the following conventions for the eigenmatrices $P$ and $Q$.
\[
 A_j=\sum_{i=0}^d P_{ij} E_i,
 \qquad
 nE_j=\sum_{i=0}^d Q_{ij} A_i.
\]
By multilinearity we may assign an arbitrary Bose--Mesner matrix to
each edge independently, giving each edge its own label if necessary.

Let $S$ be a standard planar scaffold of order $k>0$. For each
$j\in\mathbb Z/k\mathbb Z$, let $g_j$ be the open boundary arc from
$r_j$ to $r_{j+1}$ in clockwise order. For $k=1$ this is the whole
boundary except for $r_0$.

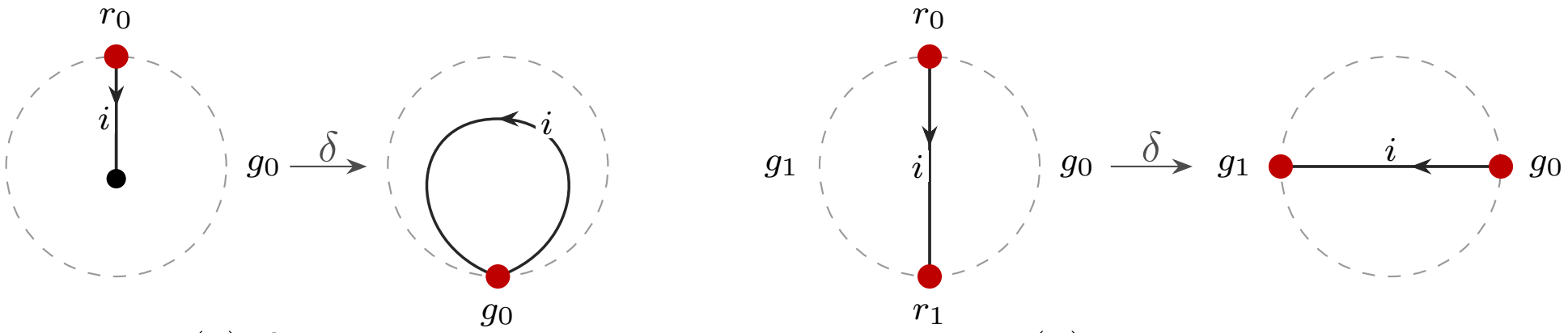
\begin{figure}[!htbp]
\centering\small
\begin{tikzpicture}[>=Stealth]
% One root: the unique boundary face is incident with both sides of the bridge.
\begin{scope}[xshift=0cm]
  \draw[seam] (0,0) circle[radius=.90cm];
  \draw[crossarrow] (0,.90)--node[lab,left]{$i$} (0,-.10);
  \node[root,label={[font=\scriptsize]above:$r_0$}] at (0,.90) {};
  \node[int] at (0,-.10) {};
  \node[font=\scriptsize,anchor=west] at (.94,0) {$g_0$};
\end{scope}
\draw[->,black!70] (1.42,0)--node[above,inner sep=1pt]{$\delta$} (2.05,0);
\begin{scope}[xshift=3.12cm]
  \draw[seam] (0,0) circle[radius=.90cm];
  % Traverse the loop from right to left across the former bridge.
  \draw[edge,postaction={decorate},decoration={markings,mark=at position .50 with {\arrow{Stealth[length=1.7mm]}}}]
    (0,-.90) .. controls (.78,-.63) and (.77,.39) .. (0,.39)
              .. controls (-.77,.39) and (-.78,-.63) .. (0,-.90);
  \node[lab] at (.40,.36) {$i$};
  \node[root,label={[font=\scriptsize]below:$g_0$}] at (0,-.90) {};
\end{scope}
% Two roots: clockwise from the top root, g_0 is the right arc.
\begin{scope}[xshift=6.65cm]
  \draw[seam] (0,0) circle[radius=.90cm];
  \draw[crossarrow] (0,.90)--node[lab,left]{$i$} (0,-.90);
  \node[root,label={[font=\scriptsize]above:$r_0$}] at (0,.90) {};
  \node[root,label={[font=\scriptsize]below:$r_1$}] at (0,-.90) {};
  \node[font=\scriptsize,anchor=west] at (.94,0) {$g_0$};
  \node[font=\scriptsize,anchor=east] at (-.94,0) {$g_1$};
\end{scope}
\draw[->,black!70] (8.13,0)--node[above,inner sep=1pt]{$\delta$} (8.80,0);
\begin{scope}[xshift=10.42cm]
  \draw[seam] (0,0) circle[radius=.90cm];
  \draw[crossarrow] (.90,0)--node[lab,above]{$i$} (-.90,0);
  \node[root,label={[font=\scriptsize]right:$g_0$}] at (.90,0) {};
  \node[root,label={[font=\scriptsize]left:$g_1$}] at (-.90,0) {};
\end{scope}
\node[font=\small] at (1.56,-1.52) {(a) One root};
\node[font=\small] at (8.535,-1.52) {(b) Two roots};
\end{tikzpicture}
\caption{Circular duals with one and two roots. In (a), the bridge crosses to a loop at the unique dual root $g_0$. In (b), the arrow crosses from the face at $g_0$ to that at $g_1$. Dashed circles are disk boundaries.}\label{fig:boundary}
\end{figure}

The $j$th root of $\delta S$ is the vertex of the face incident with
$g_j$. We also label this vertex $g_j$ in the figures.
Our left-to-right crossing convention agrees with
LTTW~\cite[Section~2]{lttw}. For order zero we use the same
convention on the oriented sphere.
Figure~\ref{fig:boundary} illustrates the one- and two-root cases.

The exponent in the normalization counts vertices of the original
scaffold. In particular, for $F=\sum_s a_s S_s$ and $|Y|=n$,
\[
 \scaf{\delta_n F}{E}{Y}
 =\sum_s a_s n^{v(S_s)}\scaf{\delta S_s}{E}{Y}.
\]
Let $\ell_s$ be the single edge labelled $s$, directed from the first
root to the second. The path $S_{ij}$ has one more vertex than $\ell_s$,
so their normalized dual evaluations are
\begin{alignat*}{2}
 \scaf{\delta_n S_{ij}}{E}{Y}
 &=n^3\gscaf[-6mu]{\begin{tikzpicture}[baseline=-.6ex,scale=.65,>=Stealth]
 \draw[edge,->] (0,0) to[bend left=48] node[lab,above]{$j$}(2,0);
 \draw[edge,->] (0,0) to[bend right=48] node[lab,below]{$i$}(2,0);
 \node[root] at (0,0){}; \node[root] at (2,0){};
 \end{tikzpicture}}{E}{Y}
 &\quad&=n^3(E_i\circ E_j),\\
 \scaf{\delta_n \ell_s}{E}{Y}
 &=n^2\gscaf{\begin{tikzpicture}[baseline=-.6ex,scale=.65,>=Stealth]
 \draw[edge,->] (0,0)--node[lab,above]{$s$}(2,0);
 \node[root] at (0,0){}; \node[root] at (2,0){};
 \end{tikzpicture}}{E}{Y}
 &\quad&=n^2E_s.
\end{alignat*}
Thus the factor $n$ in the Krein expansion comes from the extra vertex.
Indeed, on $Y$ we have
\[
 \scaf{\delta_n S_{ij}}{E}{Y}
 =\sum_{s=0}^d q_{ij}^s(Y)\scaf{\delta_n\ell_s}{E}{Y}.
\]

\subsection{Inner products of scaffolds}\label{sec:inner}

Gluing two scaffolds along their roots computes the inner product of
their evaluations. The dual of the glued graph computes the corresponding
inner product on the spectral side. We take the Hermitian inner product
to be linear in its first argument.

For real edge weights, Martin~\cite[Section~3.1]{martin} computes the inner product of two scaffold evaluations by joining each pair of corresponding roots with an edge of weight $I$ and then forgetting the root marks.
Since $I_{ab}=\delta_{ab}$, we may simply identify the corresponding roots.
To take the dual we also need a planar embedding of the resulting graph.

Let $S$ and $T$ be standard planar scaffolds of order $k>0$.
Glue the two disks along their boundaries, preserving the
clockwise direction and matching roots and boundary arcs
with the same indices.
 In particular,
when $k=2$ we match $g_0$ with $g_0$ and $g_1$ with $g_1$.
The disks now form the two hemispheres of a sphere, with the roots on the equator. 
The edge interiors lie in the open hemispheres, so no crossings are introduced. 
Forgetting the root marks gives a connected graph $G$ with
\[
 v(G)=v(S)+v(T)-k.
\]
Orient the sphere to agree with the disk of $S$. Projecting from a
point off $G$ and enclosing the image in a disk gives a standard planar
scaffold of order zero.

\begin{lemma}\label{lem:directedseam}
For $S,T$ and $G$ as above and any commutative association schemes
$X,Y$ with the indicated labels,
\begin{align*}
 \scaf{G}{A}{X}
   &=\langle\scaf{S}{A}{X},\scaf{T}{A}{X}\rangle,\\
 \scaf{G^\vee}{E}{Y}
   &=\langle\scaf{\delta S}{E}{Y},\scaf{\delta T}{E}{Y}\rangle.
\end{align*}
\end{lemma}

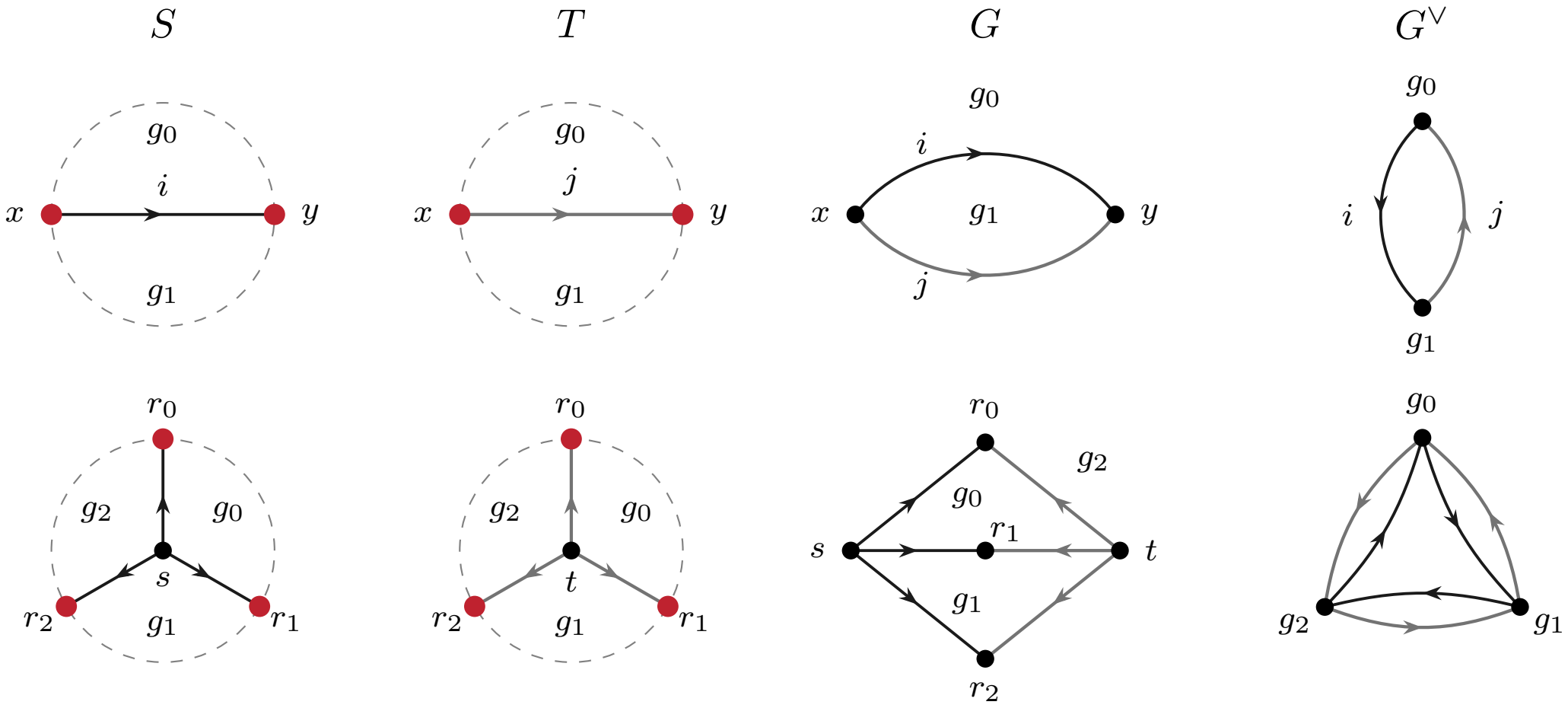
\begin{figure}[!htbp]
\centering
\begin{tikzpicture}[
  font=\scriptsize,
  sline/.style={draw=black!90,line width=.72pt},
  tline/.style={draw=black!55,line width=.8pt},
  dir/.style={postaction={decorate},decoration={markings,
    mark=at position .50 with {\arrow{Stealth[length=1.65mm,width=1.20mm]}}}},
  disk/.style={draw=black!50,thin,dashed},
  sewnvertex/.style={circle,fill=black,inner sep=1.55pt},
  rt/.style={circle,fill=rootred,inner sep=1.85pt}]
\foreach \u/\name in {0/S,3.55/T,7.15/G,10.95/{G^\vee}}
  \node[font=\small] at (\u,1.66) {$\name$};

% The two original disks have the same clockwise order.
\foreach \u/\sty/\w/\vtx in {0/sline/i/s,3.55/tline/j/t}{
  \begin{scope}[xshift=\u cm]
    \draw[disk] (0,0) circle (.97);
    \draw[\sty,dir] (-.97,0)--(.97,0);
    \node[above] at (0,.03) {$\w$};
    \node[rt,label=left:$x$] at (-.97,0) {};
    \node[rt,label=right:$y$] at (.97,0) {};
    \node at (0,.70) {$g_0$};
    \node at (0,-.70) {$g_1$};
    \begin{scope}[yshift=-2.92cm]
      \draw[disk] (0,0) circle (.97);
      \foreach \j/\a in {0/90,1/-30,2/210}{
        \draw[\sty,dir] (0,0)--(\a:.97);
        \node[rt] at (\a:.97) {};
        \node at (\a:1.24) {$r_{\j}$};
        \node at ({\a-60}:.66) {$g_{\j}$};
      }
      \node[sewnvertex] at (0,0) {};
      \node[below] at (0,-.05) {$\vtx$};
    \end{scope}
  \end{scope}
}
% The order-two gluing.
\begin{scope}[xshift=7.15cm]
  \draw[sline,dir] (-1.13,0) to[bend left=53] (1.13,0);
  \draw[tline,dir] (-1.13,0) to[bend right=53] (1.13,0);
  \node[sewnvertex,label=left:$x$] at (-1.13,0) {};
  \node[sewnvertex,label=right:$y$] at (1.13,0) {};
  \node at (0,0) {$g_1$};
  \node at (0,1.01) {$g_0$};
  \node at (-.55,.62) {$i$};
  \node at (-.55,-.62) {$j$};
\end{scope}
\begin{scope}[xshift=10.95cm]
  \draw[sline,dir] (0,.81) to[bend right=50] (0,-.81);
  \draw[tline,dir] (0,-.81) to[bend right=50] (0,.81);
  \node[sewnvertex,label=above:$g_0$] at (0,.81) {};
  \node[sewnvertex,label=below:$g_1$] at (0,-.81) {};
  \node at (-.65,0) {$i$};
  \node at (.65,0) {$j$};
\end{scope}
% Two three-root stars give K_{2,3}.
\begin{scope}[xshift=7.15cm,yshift=-2.92cm]
  \foreach \j/\h in {0/.94,1/0,2/-.94}{
    \draw[sline,dir] (-1.17,0)--(0,\h);
    \draw[tline,dir] (1.17,0)--(0,\h);
    \node[sewnvertex] at (0,\h) {};
  }
  \node[sewnvertex,label=left:$s$] at (-1.17,0) {};
  \node[sewnvertex,label=right:$t$] at (1.17,0) {};
  \node at (0,1.23) {$r_0$};
  \node at (.18,.16) {$r_1$};
  \node at (0,-1.23) {$r_2$};
  \node at (-.15,.46) {$g_0$};
  \node at (-.15,-.46) {$g_1$};
  \node at (.94,.77) {$g_2$};
\end{scope}
% In the dual, each pair of faces is joined in opposite directions.
\begin{scope}[xshift=10.95cm,yshift=-2.92cm]
  \foreach \j/\a in {0/90,1/-30,2/210}
    \coordinate (face\j) at (\a:.98);
  \foreach \a/\b in {2/0,0/1,1/2}{
    \draw[sline,dir] (face\a) to[bend right=14] (face\b);
    \draw[tline,dir] (face\b) to[bend right=21] (face\a);
  }
  \foreach \j/\a in {0/90,1/-30,2/210}{
    \node[sewnvertex] at (face\j) {};
    \node at (\a:1.28) {$g_{\j}$};
  }
\end{scope}
\end{tikzpicture}
\caption{Gluing two single edges (top) and two three-root stars (bottom).
In each row the edges from $S$ are black and those from $T$ are gray.
In the lower row the neighbours $r_0,r_1,r_2$ occur clockwise
around $s$ and counterclockwise around $t$ in $G$.
The two stars therefore give oppositely directed triangles in $G^\vee$.}
\label{fig:sew}
\end{figure}

\begin{proof}
For each assignment to the common roots, the sums over the remaining vertices of $S$ and $T$ are independent.
Summing over the common assignments gives the first identity, since the adjacency matrices are real.

For the second identity, temporarily add the $k$ boundary arcs as edges
in either disk and regard the resulting graph as a plane graph. Deleting
the added edges leaves a connected graph on the same vertices. By Euler's
formula the number of faces drops by $k$. The only faces that merge with
the exterior face are those incident with the open arcs. There must
therefore be $k$ distinct such faces.

In the complement of $G$, one can pass from one hemisphere to the
other only through an open arc of the equator. Each boundary face
has just one such arc. Thus the two faces at $g_j$ become one face
of $G$ for each $j$, and no other faces are identified.

The two hemispheres induce opposite directions along the equator.
Since we matched the clockwise traversals, the orientation of the sphere reverses the original orientation of the disk of $T$.
This exchanges the left and right sides of every directed edge of $T$ while keeping its tail and head. 
Consequently, to form $G^\vee$ we identify the equally indexed roots of $\delta S$ and $\delta T$, forget their marks and reverse every edge of $\delta T$
(Figure~\ref{fig:sew}).
As $(E_i)_{ba}=\overline{(E_i)_{ab}}$, summing over the common face values gives
\[
 \scaf{G^\vee}{E}{Y}
 =\sum_{\mathbf y\in Y^k}
   \scaf{\delta S}{E}{Y}(\mathbf y)\,
   \overline{\scaf{\delta T}{E}{Y}(\mathbf y)},
\]
as required.
\end{proof}

For example, in the first row of Figure~\ref{fig:sew} both original
edges run from $x$ to $y$. In $G^\vee$ the edge labelled $i$ runs from
$g_0$ to $g_1$ and the edge labelled $j$ runs from $g_1$ to $g_0$.
Thus
\[
 \scaf{G^\vee}{E}{Y}
 =\sum_{a,b\in Y}(E_i)_{ab}(E_j)_{ba}
 =\langle E_i,E_j\rangle.
\]

We extend the gluing operation linearly in the first argument and conjugate-linearly in the second. 

\begin{proposition}\label{cor:zero}
Let $F$ be a linear combination of standard planar scaffolds of order $k>0$. 
There is a linear combination $G_F$ of standard planar scaffolds of order zero, using no new labels, such that for all $X,Y$ as above with $|Y|=n$,
\begin{align*}
 \scaf{G_F}{A}{X}&=\|\scaf{F}{A}{X}\|^2,\\
 \scaf{\delta_n G_F}{E}{Y}&=n^{-k}\|\scaf{\delta_n F}{E}{Y}\|^2.
\end{align*}
\end{proposition}
\begin{proof}
Write $F=\sum_r a_r S_r$. 
Let $G_{rs}$ be obtained by gluing $S_r$ and $S_s$ as in Lemma~\ref{lem:directedseam}, and put
\[
 G_F=\sum_{r,s}a_r\overline{a_s}\,G_{rs}.
\]
The first identity follows from Lemma~\ref{lem:directedseam}.
For the second, the factor in the normalized dual of each term is
\[
 n^{v(G_{rs})}=n^{-k} n^{v(S_r)} n^{v(S_s)}.
\]
The second identity now follows by summing the dual identity in
Lemma~\ref{lem:directedseam} with coefficients $a_r\overline{a_s}$.
\end{proof}

Thus replacing $F=0$ by $G_F=0$ preserves its truth value under each
interpretation. The same holds for $F\ne0$. Applying this construction
separately to each premise and to the conclusion reduces an implication
to one of order zero.

\section{Planar duality and universal transfer}\label{sec:main}
We now ask which schemes preserve universally valid implications under normalized dualization. 

\subsection{Universal implications and the Petersen scheme}\label{sec:petersen}
Fix $d$ and let $\mathcal I=\{0,\dots,d\}$. The class $\mathcal C_d$
consists of all commutative $d$-class schemes, of arbitrary size, with
every labelling of the adjacency basis for which $A_0=I$.
For a target $Y$ on $n$ points, fix a labelling of its primitive idempotents
with $E_0=J/n$.

For a source $Z$, a target $Y$ and a class $\mathcal S$ of sources, write
\begin{align*}
 \Th_A(Z)&=\{\Phi:\scaf{\Phi}{A}{Z}\text{ is true}\},\\
 \Th_E^\delta(Y)&=\{\Phi:\scaf{\delta_n\Phi}{E}{Y}\text{ is true}\},\\
 \Th_A(\mathcal S)&=\bigcap_{Z\in\mathcal S}\Th_A(Z),
\end{align*}
where $\Phi$ ranges over the equational implications of
Section~\ref{sec:intro}. The kernel argument in Theorem~\ref{thm:descent}
will also apply to implications involving inequations.

Let $B$ be a single root and $R_i$ a single edge labelled $i$ directed
from its root to a new vertex. Both sides of the edge meet the same
face, so its dual is a loop.
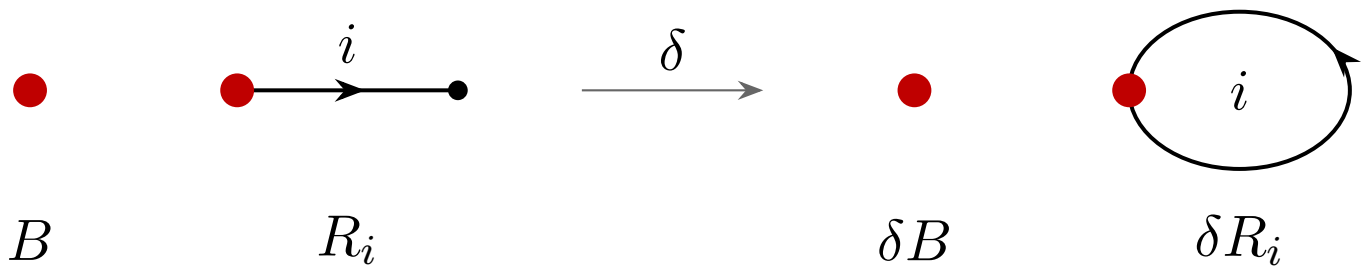
\begin{center}
\begin{tikzpicture}[root/.style={fill=red!75!black,circle,inner sep=2.25pt},edge/.style={line width=.75pt,postaction={decorate},decoration={markings,mark=at position .58 with {\arrow{Stealth[length=2mm,width=1.5mm]}}}}]
\node at (0,-.99) {$B$};
\node[root] at (0,0) {};
\node at (2.1,-.99) {$R_i$};
\draw[edge] (1.37,0)--(2.83,0);
\node at (2.1,.31) {$i$};
\node[root] at (1.37,0) {};
\fill (2.83,0) circle (1.85pt);
\draw[-{Stealth},gray!80!black] (3.65,0)--node[above,text=black]{$\delta$}(4.85,0);
\node at (5.85,-.99) {$\delta B$};
\node[root] at (5.85,0) {};
\node at (8,-.99) {$\delta R_i$};
\draw[edge] (7.27,0) arc[start angle=180,end angle=540,x radius=.73cm,y radius=.52cm];
\node[root] at (7.27,0) {};
\node at (8,0) {$i$};
\end{tikzpicture}
\end{center}
The pendant edge sums a row of $A_i^Z$, whereas its dual loop selects
a diagonal entry of $E_i^Y$. Hence
\begin{align*}
 \scaf{B}{A}{Z}   &=\one,        & \scaf{\delta B}{E}{Y}   &=\one,\\
 \scaf{R_i}{A}{Z} &=k_i^Z\one,   & \scaf{\delta R_i}{E}{Y} &=\frac{m_i^Y}{n}\one.
\end{align*}
In particular, $R_0-B=0$ holds in every source. Its unnormalized dual
evaluates to $(1/n-1)\one$, whereas normalization gives
$(n^2/n-n)\one=0$. See also LTTW~\cite[Example~2.4]{lttw}.

\begin{figure}[!htbp]\centering\small
\noindent
\begin{minipage}[c]{0.245\linewidth}\centering\rule[-1.42cm]{0pt}{2.84cm}%
% BEGIN prem1
\begin{tikzpicture}[scale=1,baseline=(current bounding box.center),>=Stealth]
\coordinate (Gx) at (-1,0);
\coordinate (Gy) at (1,0);
\coordinate (Gz0) at (0,0.86);
\draw[edge,->] (Gx)--node[lab,below]{$1$} (Gy);
\draw[edge,->] (Gx)--node[lab,above left]{$1$} (Gz0);
\draw[edge,->] (Gz0)--node[lab,above right]{$1$} (Gy);
\node[root,label={[font=\scriptsize]left:$x$}] at (Gx) {};
\node[root,label={[font=\scriptsize]right:$y$}] at (Gy) {};
\node[int] at (Gz0) {};
\end{tikzpicture}
% END prem1
\par\smallskip $D_1$\end{minipage}%
\begin{minipage}[c]{0.245\linewidth}\centering\rule[-1.42cm]{0pt}{2.84cm}%
% BEGIN premD1
\begin{tikzpicture}[scale=0.72,baseline=(current bounding box.center),>=Stealth]
\coordinate (Gg0) at (-1.5,0);
\coordinate (Gg1) at (1.5,0);
\coordinate (Gp0) at (0.0,0);
\draw[edge,->] (Gg0) to[bend left=48] node[lab,above]{$1$} (Gp0);
\draw[edge,->] (Gg0) to[bend right=48] node[lab,below]{$1$} (Gp0);
\draw[edge,->] (Gp0)--node[lab,above]{$1$} (Gg1);
\node[root,label={[font=\scriptsize]left:$g_0$}] at (Gg0) {};
\node[root,label={[font=\scriptsize]right:$g_1$}] at (Gg1) {};
\node[int] at (Gp0) {};
\end{tikzpicture}
% END premD1
\par\smallskip $\delta D_1$\end{minipage}%
\begin{minipage}[c]{0.245\linewidth}\centering\rule[-1.42cm]{0pt}{2.84cm}%
% BEGIN prem2
\begin{tikzpicture}[scale=1,baseline=(current bounding box.center),>=Stealth]
\coordinate (Gx) at (-1,0);
\coordinate (Gy) at (1,0);
\coordinate (Gz0) at (0,0.86);
\coordinate (Gz1) at (0,1.98);
\draw[edge,->] (Gx)--node[lab,below]{$1$} (Gy);
\draw[edge,->] (Gx)--node[lab,above left]{$1$} (Gz0);
\draw[edge,->] (Gz0)--node[lab,above right]{$1$} (Gy);
\draw[edge,->] (Gx)--node[lab,above left]{$1$} (Gz1);
\draw[edge,->] (Gz1)--node[lab,above right]{$1$} (Gy);
\node[root,label={[font=\scriptsize]left:$x$}] at (Gx) {};
\node[root,label={[font=\scriptsize]right:$y$}] at (Gy) {};
\node[int] at (Gz0) {};
\node[int] at (Gz1) {};
\end{tikzpicture}
% END prem2
\par\smallskip $D_2$\end{minipage}%
\begin{minipage}[c]{0.245\linewidth}\centering\rule[-1.42cm]{0pt}{2.84cm}%
% BEGIN premD2
\begin{tikzpicture}[scale=0.72,baseline=(current bounding box.center),>=Stealth]
\coordinate (Gg0) at (-1.5,0);
\coordinate (Gg1) at (1.5,0);
\coordinate (Gp0) at (-0.5,0);
\coordinate (Gp1) at (0.5,0);
\draw[edge,->] (Gg0) to[bend left=48] node[lab,above]{$1$} (Gp0);
\draw[edge,->] (Gg0) to[bend right=48] node[lab,below]{$1$} (Gp0);
\draw[edge,->] (Gp0) to[bend left=48] node[lab,above]{$1$} (Gp1);
\draw[edge,->] (Gp0) to[bend right=48] node[lab,below]{$1$} (Gp1);
\draw[edge,->] (Gp1)--node[lab,above]{$1$} (Gg1);
\node[root,label={[font=\scriptsize]left:$g_0$}] at (Gg0) {};
\node[root,label={[font=\scriptsize]right:$g_1$}] at (Gg1) {};
\node[int] at (Gp0) {};
\node[int] at (Gp1) {};
\end{tikzpicture}
% END premD2
\par\smallskip $\delta D_2$\end{minipage}%
\par\medskip
\caption{The scaffolds $D_1,D_2$ and their circular duals.
Each two-edge path crosses to a parallel pair. The last edge into
$g_1$ crosses the direct edge from $x$ to $y$.}\label{fig:prem}\end{figure}
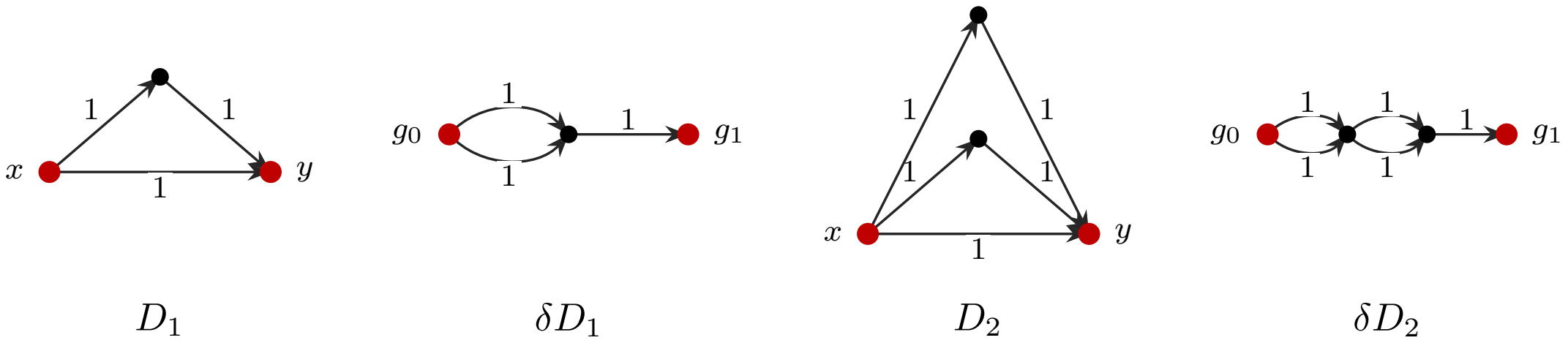

Even with this normalization, transfer can fail. For $m=1,2$, let
$D_m$ consist of an edge from $x$ to $y$ and $m$ internally disjoint
two-edge paths from $x$ to $y$, all on the same side of the edge.
Take $x,y$ as the ordered roots and label every edge $1$
(Figure~\ref{fig:prem}). Each path contributes a factor $p_{11}^1(Z)$
on the support of $A_1^Z$. In the dual, each parallel pair contributes
a factor $q_{11}^1(Y)/n$ on the image of $E_1^Y$.
Thus for any source $Z$ and any symmetric target $Y$,
\begin{alignat*}{2}
 \scaf{D_m}{A}{Z}           &=p^m A_1^Z,     &\qquad p&=p_{11}^1(Z),\\
 \scaf{\delta_n D_m}{E}{Y}  &=n^2q^m E_1^Y,  &\qquad q&=q_{11}^1(Y).
\end{alignat*}

Consider the implication
\[
 \Phi=(9D_2-20D_1=0\quad\Longrightarrow\quad D_1=0).
\]
Since $A_1^Z$ and $E_1^Y$ are nonzero, we have
\begin{align*}
 \scaf{\Phi}{A}{Z}
 &\iff \big(p(9p-20)=0\Longrightarrow p=0\big),\\
 \scaf{\delta_n\Phi}{E}{Y}
 &\iff \big(q(9q-20)=0\Longrightarrow q=0\big).
\end{align*}
The first implication holds because $p$ is an integer. Only label $1$
occurs, so it holds for every source with at least one class, as required
by LTTW~\cite[Conjecture~2.1]{lttw} with $c=1$.

For the second implication, take $Y$ to be the Petersen scheme and
$E_1^Y$ the rank-five projection onto the eigenspace of the Petersen
graph with eigenvalue $1$. Its diagonal entries are $1/2$ and its
off-diagonal entries are $\pm1/6$. Hence
\[
 E_1^Y\circ E_1^Y=\frac{2}{9}I+\frac{1}{36}J,
 \qquad q_{11}^1(Y)=\frac{20}{9}.
\]
The dual premise holds and the dual conclusion fails. This disproves
the conjecture.

\subsection{Planar duality for a fixed pair}\label{sec:descent}
Let $X,Y$ be commutative $d$-class schemes on $n$ points with the bases paired as in the Introduction. 
For a fixed pair, the scalar identity defining $X\sim_{\mathrm{pl}}Y$
will determine which equations transfer at every order.
In the symmetric self-dual case, Jaeger's map $\Psi(A_i)=nE_i$
contributes a factor $n$ for each edge. Euler's formula gives
$n^{1-v(G^\vee)}n^{e(G)}=n^{v(G)-1}$, where $e(G)$ is the number
of edges. Our identity therefore agrees with
the definition in~\cite[Equation~(57)]{jaeger}.

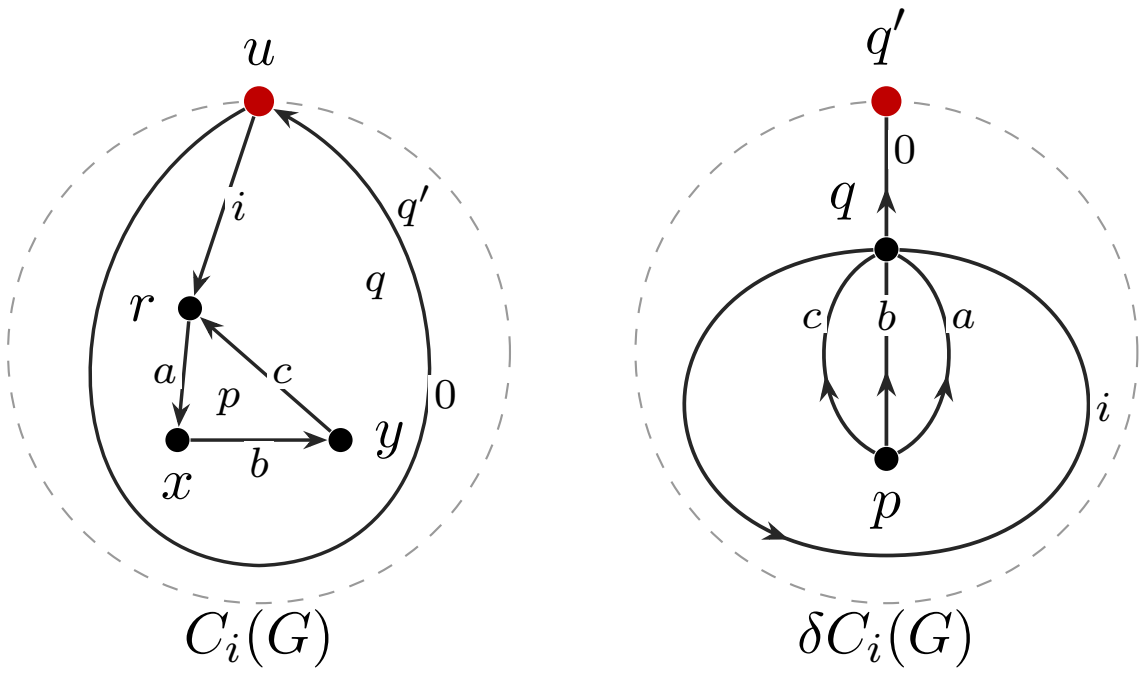
\begin{figure}[htbp]
\centering
\begin{tikzpicture}[scale=.83]
\begin{scope}
\draw[seam] (0,0) circle (2.0);
\node[root,label=above:$u$] (u) at (0,2){};
\node[int,label=left:$r$] (r) at (-.55,.35){};
\node[int,label=below:$x$] (x) at (-.65,-.7){};
\node[int,label=right:$y$] (y) at (.65,-.7){};
\draw[edge,-{Stealth[length=1.6mm]}] (r)--node[lab,left]{$a$}(x);
\draw[edge,-{Stealth[length=1.6mm]}] (x)--node[lab,below]{$b$}(y);
\draw[edge,-{Stealth[length=1.6mm]}] (y)--node[lab,right]{$c$}(r);
\draw[edge,-{Stealth[length=1.6mm]}] (u)--node[lab,right]{$i$}(r);
\draw[edge,-{Stealth[length=1.6mm]}] (u) .. controls (-1.75,1.05) and (-1.80,-1.65) .. (0,-1.70)
 .. controls (1.80,-1.65) and (1.75,1.05) .. node[lab,right,pos=.47]{$0$}(u);
\node[font=\scriptsize] at (-.24,-.40) {$p$};
\node[font=\scriptsize] at (.93,.53) {$q$};
\node[font=\scriptsize] at (1.24,1.17) {$q'$};
\node at (0,-2.28){$C_i(G)$};
\end{scope}
\begin{scope}[xshift=5.0cm]
\draw[seam] (0,0) circle (2.0);
\node[root,label=above:$q'$] (qp) at (0,2){};
\node[int,label=above left:$q$] (q) at (0,.82){};
\node[int,label=below:$p$] (p) at (0,-.85){};
\draw[crossarrow] (q)--node[lab,right,pos=.73]{$0$}(qp);
\draw[crossarrow] (q) .. controls (-2.12,.73) and (-2.14,-1.62) .. (0,-1.62)
 .. controls (2.14,-1.62) and (2.12,.73) .. node[lab,right,pos=.50]{$i$}(q);
\draw[crossarrow] (p) to[bend left=62] node[lab,left,pos=.65]{$c$} (q);
\draw[crossarrow] (p)--node[lab,pos=.71]{$b$} (q);
\draw[crossarrow] (p) to[bend right=62] node[lab,right,pos=.65]{$a$} (q);
\node at (0,-2.28){$\delta C_i(G)$};
\end{scope}
\end{tikzpicture}
\caption{The construction of $C_i(G)$ for a triangle $G$.
The bridge $u\to r$ crosses to a loop at $q$, and the enclosing
loop crosses to the bridge $q\to q'$.}
\label{fig:compiler}
\end{figure}

We first express the scalar evaluation of an order-zero scaffold $G$
as a constant vector. Choose a corner of the outer face of $G$ at a
vertex $r$. Draw an edge $u\to r$ labelled $i$ from a new vertex $u$
through this corner. Add a counterclockwise loop at $u$ labelled $0$ enclosing $G$
and the new edge. Place only $u$ on the disk boundary.
Denote the resulting one-root scaffold by $C_i(G)$
(Figure~\ref{fig:compiler}) and put $C(G)=\sum_{i=0}^d C_i(G)$.
All vertices of $G$, including $r$, are now summed over.

In the dual, the new edge crosses to a loop at the vertex $q$
corresponding to the outer face of $G$. The enclosing loop crosses
to a bridge from $q$ to the new root $q'$.
Fix the root values $x\in X$ and $y\in Y$. For assignments
$\varphi:V(G)\to X$ and $\psi:V(G^\vee)\to Y$, the two new edges
contribute the following factors after summing over $i$.
\begin{alignat*}{2}
 \sum_{i=0}^d (A_0^X)_{xx}(A_i^X)_{x,\varphi(r)}
   &= I_{xx}J_{x,\varphi(r)} &&=1,\\
 \sum_{i=0}^d (E_i^Y)_{\psi(q),\psi(q)}(E_0^Y)_{\psi(q),y}
   &= I_{\psi(q),\psi(q)}(J/n)_{\psi(q),y} &&=1/n.
\end{alignat*}
Since $v(C_i(G))=v(G)+1$, summing over the assignments gives
\begin{align*}
 \scaf{C(G)}{A}{X}
 &=\scaf{G}{A}{X}\one,\\
 n^{-1}\scaf{\delta_n C(G)}{E}{Y}
 &=n^{v(G)-1}\scaf{G^\vee}{E}{Y}\one.
\end{align*}

For each $k>0$, define two linear maps on $\mathcal F_k$ by
\begin{alignat*}{2}
 U_A&:\mathcal F_k\longrightarrow(\mathbb C^X)^{\otimes k},
   &\qquad U_A(F)&=\scaf{F}{A}{X},\\
 U_E&:\mathcal F_k\longrightarrow(\mathbb C^Y)^{\otimes k},
   &\qquad U_E(F)&=n^{-(k+1)/2}\scaf{\delta_n F}{E}{Y}.
\end{alignat*}
The exponent in $U_E$ accounts for the $k$ vertices identified in
gluing and the factor $n^{-1}$ in the order-zero identity.

\begin{theorem}\label{thm:descent}
Let $X$ and $Y$ be commutative $d$-class association
schemes on $n$ points with their bases paired as above.
The following are equivalent.
\begin{enumerate}
 \item $X\sim_{\mathrm{pl}}Y$.
 \item $\Th_A(X)=\Th_E^\delta(Y)$.
 \item For every $F\in\mathcal F_1$,
 \[
  \scaf{F}{A}{X}=0
  \quad\Longrightarrow\quad
  \scaf{\delta_n F}{E}{Y}=0.
 \]
 \item For each $k>0$, there exists a surjective linear
 isometry
 \[
  U_k:\operatorname{im}U_A\longrightarrow
      \operatorname{im}U_E
 \]
 such that $U_k\circ U_A=U_E$.
\end{enumerate}
In (4), it suffices to consider $k=1$.
Moreover, whenever these conditions hold,
\[
 k_i^X=m_i^Y,\qquad
 p_{ij}^h(X)=q_{ij}^h(Y)
\]
for all $i,j,h$, and the pairing respects transposition.
\end{theorem}

\begin{proof}
Assume (1). Let $S,T$ be standard planar scaffolds of order $k>0$
and glue them to obtain $G$ as in Lemma~\ref{lem:directedseam}.
Since $v(G)-1=v(S)+v(T)-(k+1)$, that lemma and planar duality give
\begin{align*}
 \langle U_A(S),U_A(T)\rangle
 &=\scaf{G}{A}{X}\\
 &=n^{v(G)-1}\scaf{G^\vee}{E}{Y}\\
 &=\langle U_E(S),U_E(T)\rangle.
\end{align*}
By sesquilinearity this identity holds for all pairs of elements of
$\mathcal F_k$. In particular,
\[
 \|U_A(F)\|^2=\|U_E(F)\|^2
 \qquad(F\in\mathcal F_k),
\]
and hence $\ker U_A=\ker U_E$.
Therefore the map
\[
 U_k:\operatorname{im}U_A\longrightarrow
     \operatorname{im}U_E,\qquad
 U_k(U_A(F))=U_E(F),
\]
is well defined and is a surjective linear isometry.
This proves (4).

The equality of the kernels also gives
\[
 \scaf{F}{A}{X}=0
 \quad\Longleftrightarrow\quad
 \scaf{\delta_n F}{E}{Y}=0
\]
for every $F\in\mathcal F_k$ with $k>0$.
For $k=0$, planar duality gives
\[
 \scaf{\delta_n F}{E}{Y}
 =n\scaf{F}{A}{X}.
\]
Thus every equation, and hence every implication, has the same truth
value under both interpretations. This proves (2). The argument also
applies if some equations are replaced by inequations.

Taking an empty list of premises in (2) gives (3). Condition (4) with
$k=1$ also gives (3), since $U_1$ takes zero to zero.

It remains to prove that (3) implies (1).
Let $G$ be a standard planar scaffold of order zero and put $a=\scaf{G}{A}{X}$.
By the construction of $C(G)$ above,
\[
 U_A(C(G)-aB)=0.
\]
Applying (3) and using $U_E(B)=\one$, we obtain
\begin{align*}
 0
 &=U_E(C(G)-aB)\\
 &=\left(n^{v(G)-1}\scaf{G^\vee}{E}{Y}-a\right)\one.
\end{align*}
Hence
\[
 \scaf{G}{A}{X}
 =n^{v(G)-1}\scaf{G^\vee}{E}{Y}.
\]
Since $G$ was arbitrary, we have $X\sim_{\mathrm{pl}}Y$.

Now assume the equivalent conditions hold. Applying planar duality to
a single unrooted edge labelled $i$ and its dual loop gives
$nk_i^X=n\operatorname{tr} E_i^Y=nm_i^Y$.

For the path $S_{ij}$ and the single edges $\ell_h$ of
Section~\ref{sec:setup}, apply $U_2$ to the first of the following
identities to obtain the second.
\begin{align*}
 U_A(S_{ij}) &= \sum_{h=0}^d p_{ij}^h(X)\,U_A(\ell_h),\\
 U_E(S_{ij}) &= \sum_{h=0}^d p_{ij}^h(X)\,U_E(\ell_h).
\end{align*}
Dividing the second identity by $\sqrt n$ gives
\[
 n(E_i^Y\circ E_j^Y)=\sum_{h=0}^d p_{ij}^h(X)E_h^Y.
\]
Uniqueness of the expansion in the primitive idempotents gives
$p_{ij}^h(X)=q_{ij}^h(Y)$.

Write $\mathcal A_X$ and $\mathcal A_Y$ for the two Bose--Mesner
algebras. Since $U_2(A_i^X)=\sqrt n\,E_i^Y$, the restriction
\[
 \Psi=\sqrt n\,U_2|_{\mathcal A_X}:\mathcal A_X\longrightarrow\mathcal A_Y,
 \qquad \Psi(A_i^X)=nE_i^Y,
\]
is a linear isomorphism. The product rules for the two bases and the
equalities just proved give, for $U,V\in\mathcal A_X$,
\begin{align*}
 \Psi(UV)&=\Psi(U)\circ\Psi(V), & \Psi(I)&=J,\\
 \Psi(U\circ V)&=n^{-1}\Psi(U)\Psi(V), & \Psi(J)&=nI.
\end{align*}
Reversing the single edge $\ell_i$ reverses its dual edge as well.
Applying $U_2$ to this scaffold gives
$\Psi((A_i^X)^{\mathsf T})=n(E_i^Y)^{\mathsf T}$, so the pairing
respects transposition.

The map $\Psi$ takes primitive idempotents for ordinary multiplication
to primitive idempotents for entrywise multiplication. We may therefore
index the complementary bases so that
$\Psi(E_j^X)=A_j^Y$, with $\Psi(J/n)=I$.
Expanding in the two bases gives
\[
 P^X=Q^Y,\qquad Q^X=P^Y.
\]
\end{proof}

\begin{proposition}\label{prop:reciprocity}
If $X\sim_{\mathrm{pl}}Y$, then $Y\sim_{\mathrm{pl}}X$ with the
complementary labelling defined above.
\end{proposition}
\begin{proof}
Give each edge of $G$ its own label. By multilinearity and
$\Psi(A_i^X)=nE_i^Y$, planar duality gives
\[
 \scaf{G}{w}{X}
 =n^{v(G)-1-e(G)}\scaf{G^\vee}{\Psi\circ w}{Y}
\]
for every assignment $w:E(G)\to\mathcal A_X$.

Let $H$ be a standard planar scaffold of order zero
and write $H^{\mathrm{rev}}$ for the graph obtained by
reversing every edge of $H$.
By the definition of directed duality,
\[
 (H^\vee)^\vee\cong H^{\mathrm{rev}}.
\]
Hence, taking $G=(H^\vee)^{\mathrm{rev}}$, we have
$G^\vee\cong H$.

Give each edge of $G$ the weight $E_j^X$ when its dual edge in $H$
has label $j$. Since $\Psi(E_j^X)=A_j^Y$, we obtain
\begin{align*}
 \scaf{G}{E}{X}
 &=n^{v(G)-1-e(G)}\scaf{H}{A}{Y}\\
 &=n^{1-v(H)}\scaf{H}{A}{Y},
\end{align*}
where the second equality follows from Euler's formula.
Since the primitive idempotents are Hermitian,
\[
 \scaf{G}{E}{X}
 =\overline{\scaf{H^\vee}{E}{X}}.
\]
Taking complex conjugates and using the fact that
the adjacency matrices are real, we obtain
\[
 \scaf{H}{A}{Y}
 =n^{v(H)-1}\scaf{H^\vee}{E}{X}.
\]
Thus $Y\sim_{\mathrm{pl}}X$.
\end{proof}

\subsection{A characterization of universal transfer}\label{sec:recover}

\begin{theorem}[Theorem A]\label{thm:exact}
Let $Y$ be a commutative $d$-class scheme on $n$ points with its complete primitive idempotent basis labelled. Then
\begin{align*}
 Y\in\D\quad\Longleftrightarrow\quad \Th_A(\mathcal C_d)\subseteq\Th_E^\delta(Y).
\end{align*}
For each feasible pair $(n,d)$, there is a single implication
$F_n=0\Rightarrow H=0$, valid throughout $\mathcal C_d$, whose
normalized dual holds precisely at those $n$-point $d$-class schemes in $\D$.
Both $F_n$ and $H$ are integer linear combinations of one-root
scaffolds. All summands in both combinations can be chosen to have
the same number of vertices. The premise holds in every $n$-point
scheme in $\mathcal C_d$.
\end{theorem}

\begin{proof}
If $X$ is a planar dual of $Y$, then Theorem~\ref{thm:descent} gives
\[
 \Th_A(\mathcal C_d)\subseteq\Th_A(X)=\Th_E^\delta(Y).
\]
For the converse, we construct a single implication. Its premise fixes
the size of the source. Its conclusion tests whether one source of
that size reproduces all the required scalar evaluations.

Fix $Z\in\mathcal C_d$. On one-root scaffolds we use the evaluations
$\scaf{\,\cdot\,}{A}{Z}$ and $n^{-1}\scaf{\delta_n(\,\cdot\,)}{E}{Y}$.
Both take the value $\one$ on the singleton $B$.

For one-root scaffolds $R,S$, form $R\star S$ by placing them in
disjoint sectors of a disk, from left to right as in Figure~\ref{fig:wedge}, and identifying
only their roots. Fixing the common root value makes the two sums
independent. Only the outer faces merge, so the duals also share
just their root. Since $v(R\star S)=v(R)+v(S)-1$, we obtain
\begin{align*}
 \scaf{R\star S}{A}{Z}&=\scaf{R}{A}{Z}\circ\scaf{S}{A}{Z},\\
 n^{-1}\scaf{\delta_n(R\star S)}{E}{Y}
 &=\big(n^{-1}\scaf{\delta_nR}{E}{Y}\big)\circ\big(n^{-1}\scaf{\delta_nS}{E}{Y}\big).
\end{align*}
Here $\circ$ denotes entrywise multiplication of vectors. Extend
$\star$ bilinearly and represent a constant $c$ by $cB$.
For iterated products, fix an order of the factors and a bracketing.
Taking the product with $R_0$ adds one vertex and preserves both
evaluations.

\begin{figure}[!htbp]
\centering\small
\begin{tikzpicture}[>=Stealth]
\foreach \offset/\lab in {0/j,7.35/0}{
 \begin{scope}[xshift=\offset cm]
  \draw[crossarrow] (0,.55) -- node[lab,left=2pt]{$i$} (-.84,-.55);
  \draw[crossarrow] (0,.55) -- node[lab,right=2pt]{$\lab$} (.84,-.55);
  \node[root,label={[font=\scriptsize]above:$r_0$}] at (0,.55) {};
  \node[int] at (-.84,-.55) {};
  \node[int] at (.84,-.55) {};
  \node at (0,-1.04) {$R_i\star R_{\lab}$};
  \draw[->,black!70] (1.24,.06)--node[above,inner sep=1pt]{$\delta$} (1.96,.06);
  \begin{scope}[xshift=3.68cm]
   \draw[crossarrow] (0,.55) .. controls (-1.72,1.03) and (-1.72,-1.80) .. (0,.55);
   \draw[crossarrow] (0,.55) .. controls (1.72,-1.80) and (1.72,1.03) .. (0,.55);
   \node[font=\scriptsize] at (-.83,.12) {$i$};
   \node[font=\scriptsize] at (.83,.12) {$\lab$};
   \node[root,label={[font=\scriptsize]above:$g_0$}] at (0,.55) {};
   \node at (0,-1.04) {$\delta(R_i\star R_{\lab})$};
  \end{scope}
 \end{scope}
}
\end{tikzpicture}
\caption{The root wedge and its circular dual. When $j=0$, the
new leaf contributes $1$ and the dual loop contributes $1/n$,
which cancels the extra factor $n$ in the normalization.}\label{fig:wedge}
\end{figure}
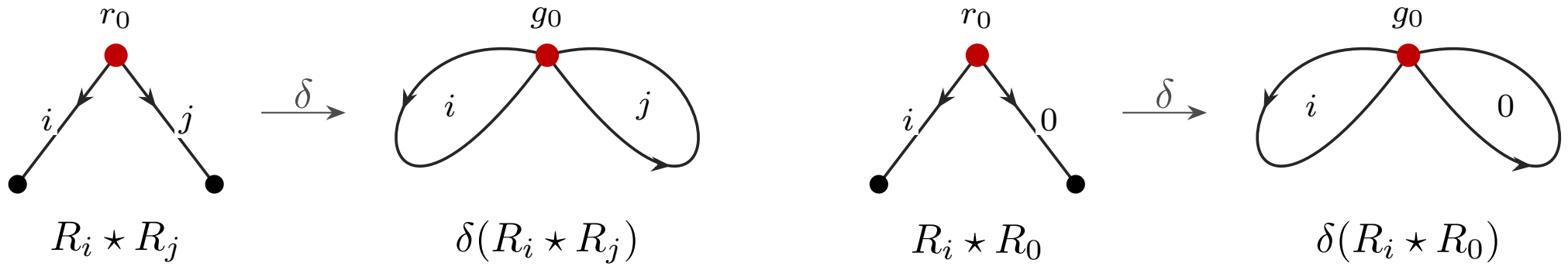

To fix the size of the source, put
\[
 F_n=\sum_{i=0}^d R_i-nB.
\]
For $|Z|=N$ and $|Y|=n$ we have
\begin{alignat*}{2}
 \scaf{F_n}{A}{Z}
   &=\left(\sum_{i=0}^d k_i^Z-n\right)\one &&=(N-n)\one,\\
 n^{-1}\scaf{\delta_n F_n}{E}{Y}
   &=\left(\sum_{i=0}^d m_i^Y-n\right)\one &&=0.
\end{alignat*}
Thus $F_n=0$ holds precisely at the $n$-point sources, and its
normalized dual holds at every $n$-point target.

Let $\mathcal G$ be the set of order-zero standard planar scaffolds
over $\mathcal I$. Let $\mathcal X_{n,d}$ consist of the commutative
$d$-class schemes on $[n]=\{1,\dots,n\}$ with all adjacency labellings
fixing $A_0=I$. Consider the following two families of functions on
$\mathcal G$.
\begin{align*}
 a_X(G)&=\scaf{G}{A}{X},\\
 b_Y(G)&=n^{v(G)-1}\scaf{G^\vee}{E}{Y}.
\end{align*}
Here $X$ ranges over $\mathcal X_{n,d}$ and $Y$ over the commutative
$d$-class schemes on $[n]$ with all spectral labellings fixing $E_0=J/n$.
There are only finitely many functions in the union of these families.
By definition, $a_X=b_Y$ if and only if $X\sim_{\mathrm{pl}}Y$.

For each pair of distinct functions in this union, choose a scaffold
on which they differ. List the chosen scaffolds together with the
unrooted singleton as $G_1,\dots,G_m$. Choose an integer $t$ such that
\[
 h(f)=\sum_{j=1}^m t^{j-1}f(G_j)
\]
is injective on the union. This is possible because each distinct pair
excludes only the finitely many roots of a nonzero polynomial in $t$.
Put
\begin{align*}
 W=\sum_{j=1}^m t^{j-1} C(G_j),\quad
 H=\mathop{\star}_{X\in\mathcal X_{n,d}}\big(W-h(a_X)B\big).
\end{align*}
Each $h(a_X)$ is an integer because adjacency evaluations count
assignments. By the construction of $C(G)$,
\begin{align*}
 \scaf{W}{A}{Z}&=h(a_Z)\one && (|Z|=n),\\
 n^{-1}\scaf{\delta_n W}{E}{Y}&=h(b_Y)\one && (|Y|=n).
\end{align*}
Here we identify the point set of each scheme with $[n]$.
Multiplicativity under $\star$ now gives
\begin{align*}
 \scaf{H}{A}{Z}
   &=\left(\prod_{X\in\mathcal X_{n,d}}\bigl(h(a_Z)-h(a_X)\bigr)\right)\one,\\
 n^{-1}\scaf{\delta_n H}{E}{Y}
   &=\left(\prod_{X\in\mathcal X_{n,d}}\bigl(h(b_Y)-h(a_X)\bigr)\right)\one.
\end{align*}
If $Z$ satisfies $F_n=0$, then $|Z|=n$ and the factor indexed by
$Z$ in the first product vanishes. Hence
$\Phi=(F_n=0\Rightarrow H=0)$ is valid throughout $\mathcal C_d$.

At an $n$-point target $Y$ the dual premise always holds. Thus the
normalized dual of $\Phi$ holds exactly when the second product vanishes,
that is, when $h(b_Y)=h(a_X)$ for some $X\in\mathcal X_{n,d}$.
By injectivity this is equivalent to $b_Y=a_X$, so the same $X$ works
for every $G\in\mathcal G$. This proves the converse.

All coefficients are integers. Taking successive root wedges with
$R_0$ makes the number of vertices the same in every summand of
$F_n$ and $H$ without changing either evaluation.
\end{proof}

\subsection{Consequences}\label{sec:consequences}
\begin{corollary}\label{cor:class}
Let $\D_d$ consist of the members of $\mathcal C_d$ whose underlying
schemes admit a planar dual. Then $\D_d$ is the largest subclass
$\mathcal S\subseteq\mathcal C_d$ such that
\[
 \Th_A(\mathcal S)\subseteq\Th_E^\delta(Y)
\]
for every $Y\in\mathcal S$ and every labelling of its primitive
idempotents with $E_0=J/|Y|$.
\end{corollary}

\begin{proof}
A permutation of the nonprincipal idempotents of $Y$ can be matched
by the same permutation of the nonidentity relations of a planar dual.
Thus the existence of a planar dual is independent of the spectral
labelling.

Suppose $\mathcal S$ satisfies the stated condition. For each
$Y\in\mathcal S$ and each such labelling,
\[
 \Th_A(\mathcal C_d)\subseteq\Th_A(\mathcal S)
 \subseteq\Th_E^\delta(Y).
\]
Hence $\mathcal S\subseteq\D_d$ by
Theorem~\ref{thm:exact}.

Conversely, fix $Y\in\D_d$ and any such spectral labelling. Choose
a planar dual $X$ with the corresponding adjacency labelling.
By Proposition~\ref{prop:reciprocity}, $X$ itself admits a planar dual.
Hence $X\in\D_d$, and Theorem~\ref{thm:descent} gives
\[
 \Th_A(\D_d)\subseteq\Th_A(X)=\Th_E^\delta(Y).
\]
This proves the maximality of $\D_d$.
\end{proof}

\begin{corollary}[Theorem B]\label{cor:pqrows}
Let $Y$ be a symmetric scheme with a $Q$-polynomial ordering
$E_0,\dots,E_d$, where $d\ge1$.
Let $\mathcal P_d$ consist of all symmetric $P$-polynomial schemes of diameter $d$ with the distance labels. 
Then
\begin{align*}
 \Th_A(\mathcal P_d)\subseteq\Th_E^\delta(Y)
 \quad\Longleftrightarrow\quad Y\in\D .
\end{align*}
\end{corollary}
\begin{proof}
Since $\mathcal P_d\subseteq\mathcal C_d$, we have $\Th_A(\mathcal C_d)\subseteq\Th_A(\mathcal P_d)$. 
The stated inclusion thus implies $Y\in\D$ by Theorem~\ref{thm:exact}. 
Conversely, suppose $Y\in\D$ and let $X$ be a planar dual.
By Theorem~\ref{thm:descent}, the pairing respects transposition, so
$X$ is symmetric. Moreover, $p_{ij}^h(X)=q_{ij}^h(Y)$. Multiplication
by $A_1^X$ in the paired basis is therefore irreducibly tridiagonal,
so the given labels are the distance labels and $X\in\mathcal P_d$.
It follows that $\Th_A(\mathcal P_d)\subseteq\Th_A(X)=\Th_E^\delta(Y)$.
\end{proof}

\section{Examples of planar duality}\label{sec:models}
A symmetric scheme is
\emph{formally self-dual} in the given orderings if $P=Q$.
For such a scheme, \emph{$K_4$ duality} means that the planar
self-duality identity holds for every edge labelling of the
unrooted plane graph $K_4$.
\subsection{The Higman--Sims scheme}

Translation schemes admit planar duals. The Higman--Sims scheme shows
that the converse fails even for primitive symmetric schemes.

\begin{proposition}\label{prop:hs}
The Higman--Sims scheme is planar self-dual when the adjacency matrices are ordered by distance and the primitive idempotents by the eigenvalues $22,-8,2$.
It is primitive and is not a translation scheme.
\end{proposition}

\begin{proof}
The Higman--Sims graph has parameters
$(100,22,0,6)$~\cite[Section~6.1]{harpe}.
Both the graph and its complement are connected,
so the scheme is primitive.
With the prescribed orderings, its eigenmatrices are
\[
 P=Q=
 \begin{pmatrix}
  1&22&77\\
  1&-8&7\\
  1&2&-3
 \end{pmatrix}.
\]
Since $P=Q$, the map $\Psi(A_i)=100E_i$ also satisfies
$\Psi(E_i)=A_i$ and defines a duality in Jaeger's sense.
The triple intersection numbers tabulated by de la Harpe%
~\cite[Table~II]{harpe} show that the scheme is triply
regular. Its Bose--Mesner algebra has dimension three, so it satisfies
$K_4$ duality by Jaeger~\cite[Proposition~17]{jaeger}.
Triple regularity now gives planar self-duality
by~\cite[Proposition~18]{jaeger}.

Finally, the Higman--Sims graph admits no abelian
regular automorphism group
\cite[Section~4]{PDSS}.
Hence its association scheme is not a translation scheme.
\end{proof}

Combining Proposition~\ref{prop:hs} with the Petersen example in
Section~\ref{sec:petersen} and translation duality
\cite[Theorem~2.3]{lttw}, we obtain
\[
 \{\text{translation schemes}\}
 \subsetneq \D
 \subsetneq
 \{\text{commutative association schemes}\}.
\]

\subsection{Two Latin square schemes}

Jaeger~\cite[p.~142, item~(b)]{jaeger}
asked whether there exists a self-dual Bose--Mesner
algebra satisfying $K_4$ duality but not planar duality.
We answer this question affirmatively in dimension three.

The distinction between an unrooted and a rooted $K_4$ is crucial.
Jaeger's identity compares scalar evaluations, in which all vertices
are summed over. A planar dual also imposes a condition on the
evaluation with one vertex fixed.

\begin{lemma}\label{lem:constant}
If $Y$ admits a planar dual, then every one-root
standard planar scaffold with edge weights in the
Bose--Mesner algebra of $Y$ has constant evaluation.
\end{lemma}

\begin{proof}
By Proposition~\ref{prop:reciprocity} we may choose $X$ and complementary
labellings so that $Y\sim_{\mathrm{pl}}X$. Put $n=|Y|$.
Let $S$ have root $r$ and write $f=\scaf{S}{A}{Y}$.
Move $r$ just inside the disk and place a new root $r'$ at its former
position. Join $r'$ to $r$ by an edge labelled $i$ directed towards $r$.
Call the resulting scaffold $S_i$ and put $T=\sum_{i=0}^d S_i$.

On the adjacency side, the old root is now summed over. On the dual
side, the new edge crosses to a loop at the unique dual root.
Consequently, for $x\in Y$ and $y\in X$,
\begin{align*}
 \scaf{T}{A}{Y}(x)
   &=\sum_{z\in Y}\left(\sum_{i=0}^d A_i^Y\right)_{xz} f(z)
     =(Jf)(x),\\
 \scaf{\delta T}{E}{X}(y)
   &=\left(\sum_{i=0}^d E_i^X\right)_{yy}\scaf{\delta S}{E}{X}(y)
     =\scaf{\delta S}{E}{X}(y).
\end{align*}
Since $v(S_i)=v(S)+1$, the second identity gives
$\scaf{\delta_n(T-nS)}{E}{X}=0$. By Theorem~\ref{thm:descent},
$\scaf{T-nS}{A}{Y}=0$. Thus $Jf=nf$, so $f$ is constant.
The assertion for arbitrary edge weights follows by expanding each
weight in the adjacency basis and using multilinearity.
\end{proof}

\begin{proposition}\label{prop:latin}
There exist two symmetric $Q$-polynomial association schemes
with the same eigenmatrices, both formally self-dual and satisfying
$K_4$ duality, such that one admits a planar dual and the other does not.
\end{proposition}
\begin{proof}
Consider the Latin squares
\[
L_1=\begin{pmatrix}
0&1&2&3&4\\1&2&3&4&0\\2&3&4&0&1\\3&4&0&1&2\\4&0&1&2&3
\end{pmatrix},
\qquad
L_2=\begin{pmatrix}
1&2&3&4&5\\2&1&4&5&3\\3&5&1&2&4\\4&3&5&1&2\\5&4&2&3&1
\end{pmatrix}.
\]
Here $L_1$ is the addition table of $\mathbb Z_5$ and $L_2$ is the
square in Abiad, De Boeck and Zeijlemaker~\cite[Figure~14]{ADZ}.
For each square, index the cells by $(i,j)$ with
$1\le i,j\le 5$, numbering rows from top to bottom and columns from
left to right. Let $A_1$ be the adjacency matrix of the graph in which
two distinct cells are adjacent if they agree in row, column or symbol.
Put $A_0=I$ and $A_2=J-I-A_1$.

Both Latin square graphs are strongly regular with
$(v,k,\lambda)=(25,12,5)$~\cite[Section~4]{ADZ}.
Ordering the primitive idempotents by the eigenvalues $12,2,-3$
of $A_1$ gives
\[
 P=Q=\begin{pmatrix}1&12&12\\1&2&-3\\1&-3&2\end{pmatrix}.
\]
The distance ordering is $P$-polynomial. Since $P=Q$, both schemes
are formally self-dual and the indicated ordering of the primitive
idempotents is $Q$-polynomial.
Their Bose--Mesner algebras have dimension three, so both satisfy
$K_4$ duality by Jaeger~\cite[Proposition~17]{jaeger}.
The scheme of $L_1$ is a translation scheme on $\mathbb Z_5^2$
and hence admits a planar dual by~\cite[Theorem~2.3]{lttw}.

Let $Y$ be the scheme of $L_2$. Take the plane $K_4$ shown below
as a scaffold $S$ with one root $r$ and all six edges labelled $1$.
For a fixed value $x\in Y$ at $r$, write $M=A_1^Y$ and put
\[
 f(x)=\scaf{S}{A}{Y}(x)
 =\sum_{a,b,c\in Y} M_{xa}M_{xb}M_{xc}M_{ab}M_{ac}M_{bc}.
\]
Thus $f(x)$ counts ordered triples of pairwise adjacent neighbours
of $x$. Summing over these triples gives the array on the right,
with rows and columns indexed as in $L_2$.
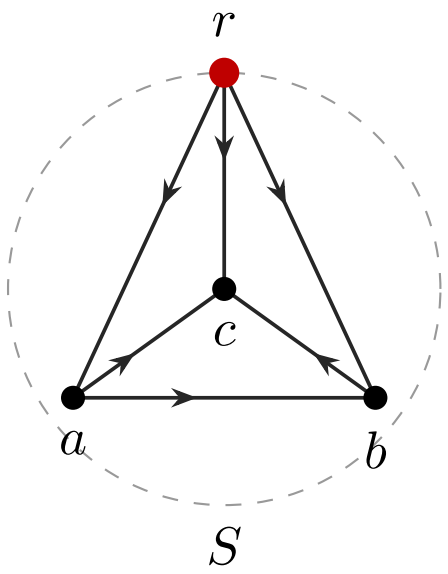
\[
\begingroup
\setlength{\arraycolsep}{3.2pt}
\vcenter{\hbox{\begin{tikzpicture}[font=\small]
\draw[seam] (0,0) circle (1.43);
\coordinate (x) at (0,1.43);
\coordinate (a) at (-1,-.72);
\coordinate (b) at (1,-.72);
\coordinate (c) at (0,0);
\foreach \u/\v in {x/a,x/b,x/c,a/b,a/c,b/c}
  \draw[crossarrow] (\u) -- (\v);
\node[root,label=above:$r$] at (x) {};
\node[int,label=below:$a$] at (a) {};
\node[int,label=below:$b$] at (b) {};
\node[int,label=below:$c$] at (c) {};
\node at (0,-1.7) {$S$};
\end{tikzpicture}}}
\qquad
\bigl(f((i,j))\bigr)_{i,j=1}^5=
\begin{pmatrix}
96&78&78&78&78\\78&78&72&72&72\\78&72&78&72&72\\
78&72&72&78&72\\78&72&72&72&78
\end{pmatrix}.
\endgroup
\]
Since $f((1,1))=96$ and $f((2,3))=72$, Lemma~\ref{lem:constant}
rules out every planar dual of $Y$.
\end{proof}

LTTW~\cite[footnote~8]{lttw} observed that their
conjecture would imply that the dual evaluation of a
standard planar scaffold is independent of its embedding.
The same Latin square scheme shows that this need not hold.

\begin{proposition}\label{prop:embedding}
There exists a connected one-root scaffold with every edge
labelled $1$ admitting two standard planar embeddings
$S_0$ and $S_1$ such that
\[
 \scaf{S_0}{A}{Z}=\scaf{S_1}{A}{Z}=0
\]
for every association scheme $Z$ with at least one class,
whereas
\[
 \scaf{\delta_n S_0}{E}{Y}=0,
 \qquad
 \scaf{\delta_n S_1}{E}{Y}\ne0
\]
for some association scheme $Y$ on $n$ points.
\end{proposition}

\begin{proof}
Retain the notation of Proposition~\ref{prop:latin}.
Add a loop labelled $1$ at the root of the $K_4$
used there. In $S_0$ the loop encloses an empty region,
while in $S_1$ it encloses the rest of the $K_4$.
The loop contributes a diagonal entry of $A_1^Z$,
so both adjacency evaluations vanish.
The two embeddings and their circular duals are shown
below, with all edge labels omitted.

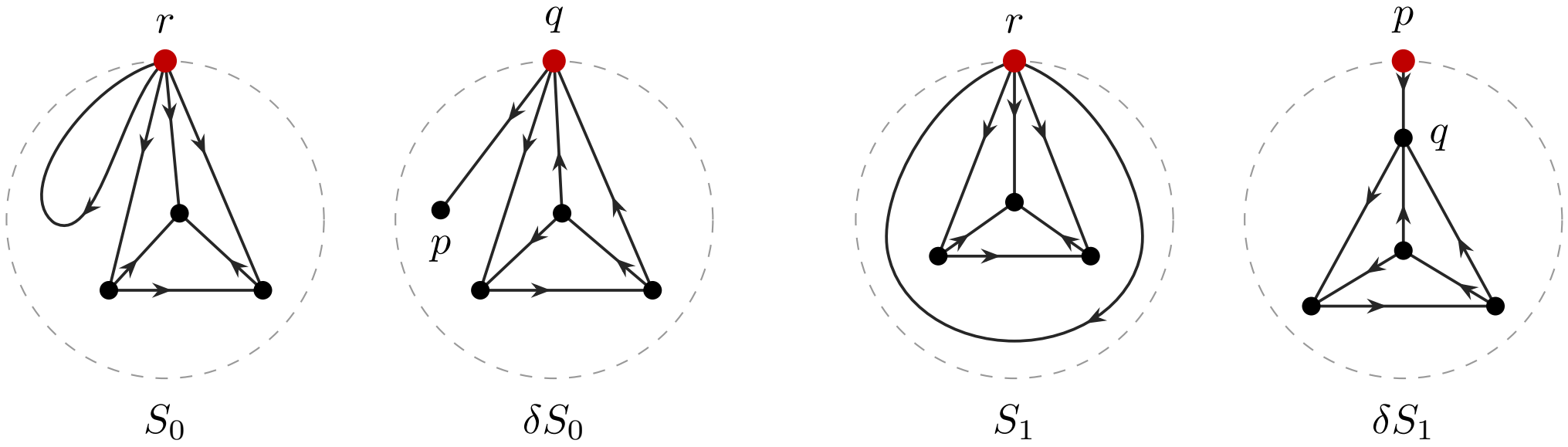
\begin{center}
\begin{tikzpicture}[scale=.68,font=\small]

% S_0
\begin{scope}
\draw[seam] (0,0) circle (2);
\coordinate (r) at (0,2);
\coordinate (a) at (-.71,-.89);
\coordinate (b) at (1.23,-.89);
\coordinate (c) at (.18,.08);
\draw[crossarrow] (r)
  .. controls (-.56,1.50) and (-.83,-.35) .. (-1.40,-.04)
  .. controls (-1.96,.38) and (-.92,1.80) .. (r);
\foreach \s/\t in {r/a,r/b,r/c,a/b,a/c,b/c}
  \draw[crossarrow] (\s)--(\t);
\foreach \s in {a,b,c}
  \node[int] at (\s) {};
\node[root,label=above:$r$] at (r) {};
\node at (0,-2.55) {$S_0$};
\end{scope}

% delta S_0
\begin{scope}[shift={(4.9,0)}]
\draw[seam] (0,0) circle (2);
\coordinate (q) at (0,2);
\coordinate (p) at (-1.43,.12);
\coordinate (v) at (-.93,-.89);
\coordinate (u) at (1.24,-.89);
\coordinate (w) at (.10,.08);
\foreach \s/\t in {q/p,u/q,q/v,v/u,w/q,u/w,w/v}
  \draw[crossarrow] (\s)--(\t);
\foreach \s in {u,v,w}
  \node[int] at (\s) {};
\node[int,label=below:$p$] at (p) {};
\node[root,label=above:$q$] at (q) {};
\node at (0,-2.55) {$\delta S_0$};
\end{scope}

% S_1
\begin{scope}[shift={(10.7,0)}]
\draw[seam] (0,0) circle (2);
\coordinate (r) at (0,2);
\coordinate (a) at (-.96,-.46);
\coordinate (b) at (.96,-.46);
\coordinate (c) at (0,.22);
\draw[crossarrow] (r)
  .. controls (1.01,1.68) and (1.72,.34) .. (1.60,-.39)
  .. controls (1.48,-1.09) and (.76,-1.53) .. (0,-1.53)
  .. controls (-.76,-1.53) and (-1.48,-1.09) .. (-1.60,-.39)
  .. controls (-1.72,.34) and (-1.01,1.68) .. (r);
\foreach \s/\t in {r/a,r/b,r/c,a/b,a/c,b/c}
  \draw[crossarrow] (\s)--(\t);
\foreach \s in {a,b,c}
  \node[int] at (\s) {};
\node[root,label=above:$r$] at (r) {};
\node at (0,-2.55) {$S_1$};
\end{scope}

% delta S_1
\begin{scope}[shift={(15.6,0)}]
\draw[seam] (0,0) circle (2);
\coordinate (p) at (0,2);
\coordinate (q) at (0,1.03);
\coordinate (v) at (-1.16,-1.09);
\coordinate (u) at (1.16,-1.09);
\coordinate (w) at (0,-.39);
\foreach \s/\t in {p/q,u/q,q/v,v/u,w/q,u/w,w/v}
  \draw[crossarrow] (\s)--(\t);
\foreach \s in {u,v,w}
  \node[int] at (\s) {};
\node[int,label=right:$q$] at (q) {};
\node[root,label=above:$p$] at (p) {};
\node at (0,-2.55) {$\delta S_1$};
\end{scope}

\end{tikzpicture}
\end{center}

Let $Y$ be the scheme of $L_2$, and write
$M=A_1^Y$ and $E_1=E_1^Y$.
From the eigenmatrix we have
\[
 E_1=\frac1{25}(15I+5M-3J).
\]
Let $g$ be the evaluation of the rooted $K_4$
with all six edge weights equal to $E_1$.
A direct calculation gives
\begin{align*}
 g(x)
 &=\sum_{a,b,c\in Y}
 (E_1)_{xa}(E_1)_{xb}(E_1)_{xc}
 (E_1)_{ab}(E_1)_{ac}(E_1)_{bc}\\
 &=25^{-3}f(x),
\end{align*}
where $f$ is the vector computed in
Proposition~\ref{prop:latin}.

In both duals the loop becomes a pendant edge
joining $p$ to a vertex $q$ of the $K_4$.
The dual root is $q$ in $\delta S_0$ and $p$ in
$\delta S_1$.
Since $E_1\one=0$, we obtain
\begin{align*}
 \scaf{\delta_{25}S_0}{E}{Y}
 &=25^4\bigl(g\circ(E_1\one)\bigr)=0,\\
 \scaf{\delta_{25}S_1}{E}{Y}
 &=25^4 E_1g=25E_1f.
\end{align*}
The entry of $25E_1f$ at $(1,1)$ is $432\neq 0$.
\end{proof}

\section{Open problems}\label{sec:openproblems}
The example of thinness and dual thinness in Section~\ref{sec:intro}
raises a question about proofs. A calculation can work in both polynomial
settings even when the two schemes have different numbers of points
and hence cannot be planar duals.

\begin{question}
Can one characterize which pairs of dual statements
in the $P$-polynomial and $Q$-polynomial settings
admit a common proof?
More generally, can one develop a mathematical
framework that explains this phenomenon?
\end{question}

The duality considered in this paper preserves
the logical form of scaffold implications.

\begin{question}
To what extent can the characterization in Theorem~A
be extended to richer logical languages involving
additional predicates and quantifiers?
\end{question}

\section*{Declaration of generative AI use}
The author used ChatGPT (OpenAI) to explore mathematical arguments,
check proofs and computations, prepare figures and edit the manuscript.
The author takes full responsibility for the contents of the paper.

\end{document}